\documentclass[pdflatex,sn-mathphys-num]{sn-jnl}

\usepackage{graphicx}%
\usepackage{multirow}%
\usepackage{amsmath,amssymb,amsfonts}%
\usepackage{amsthm}%
\usepackage{mathrsfs}%
\usepackage[title]{appendix}%
\usepackage{xcolor}%
\usepackage{textcomp}%
\usepackage{manyfoot}%
\usepackage{booktabs}%
\usepackage{algorithm}%
\usepackage{algorithmicx}%
\usepackage{algpseudocode}%
\usepackage{listings}%

\newtheorem{theorem}{Theorem}
\newtheorem{example}{Example}%
\newtheorem{lemma}{Lemma}%
\newtheorem{remark}{Remark}%
\newtheorem{corollary}{Corollary}%

\begin{document}

\title[On the choice of Leggett-Williams functionals]{On the choice of Leggett-Williams functionals for localization of solutions }

\author*[1,2]{\fnm{Andrei} \sur{Stan}}\email{andrei.stan@ubbcluj.ro}

\affil*[1]{ \orgname{Department of Mathematics, Babeș-Bolyai
University}, \orgaddress{\city{Cluj-Napoca}, \postcode{400084}, \country{Romania}}}

\affil[2]{ \orgname{Tiberiu Popoviciu
Institute of Numerical Analysis, Romanian Academy}, \orgaddress{ \city{Cluj-Napoca}, \postcode{400110}, \country{Romania}}}








\abstract{The scope of this paper is to study the connection between the set where we aim to localize a solution and the equation under consideration. We show that, under a convexity or concavity assumption on the nonlinearity, a new weighted integral functional is a good choice for localization in the sense of Leggett and Williams. With this functional, the condition on the nonlinearity at one of the two localization levels is expressed in terms of an eigenvalue-type constant. The results cover both single equations and systems, and are illustrated on the Dirichlet problem and on the periodic problem for first order equations.}

\maketitle

\section {Introduction}
In \cite{LW}, Leggett and Williams extended Krasnosel'ski\u{\i}'s compression--expansion theorem by replacing the conical shell $r<\|u\|<R$, determined by the norm, with sets determined by functionals. Since then, this idea has been developed in several directions: compression--expansion theorems with weaker or more general boundary conditions \cite{Kwong, BDM}; localization in sets defined by a norm and a seminorm, or by two norms \cite{P05, P12a, P12b, KP24, IMP15}; applications to various classes of problems, such as periodic, quasilinear and multivalued problems \cite{Wang2004, Wang2006, HW07, PR23, CIP17}; and extensions to systems, where the compression--expansion conditions are imposed componentwise \cite{precup, P09b, IP09, CCI14, PR19, RL23, IMR24, jorge}.



A natural question is the following: when localizing a solution in the sense of Leggett and Williams, that is, in a set of the form $\gamma(u)>r$, $\Gamma(u)<R$, with $\gamma$ and $\Gamma$ two functionals, which functionals should be used? A general answer is not to be expected, and even in particular cases it depends on what ``best'' means (for instance, that it yields weaker conditions on the nonlinearity). Still, some functionals clearly perform better than others, and our aim is to give a partial answer in this direction for some classes of problems.

Inspired by the very interesting paper \cite{WL06}, where the conditions on the nonlinearity were expressed in terms of the principal characteristic value of the linear integral operator associated with the problem ($\liminf_{u\to 0^+}f(u)/u>\mu_1$ and $\limsup_{u\to\infty}f(u)/u<\mu_1$), we show that, if the nonlinearity satisfies a suitable convexity or concavity condition, then a weighted $L^p$ functional is a good choice. Thus, we obtain that at a finite level $r$, the nonlinearity needs to satisfy only $\mathcal{C}f(r)>r$ or $\mathcal{C}f(R)<R$, where $1/\mathcal{C}$ plays the role of $\mu_1$.
For example, in the case of the Dirichlet problem, where $\mu_1=\pi^2$ (see \cite[Theorem 5.1, Example 5.2]{WL06}), the eigenvalue-type conditions in \cite{WL06} compare $f(u)/u$ with $\pi^2$ in the limit at $0$ and at $\infty$. In our case, the lower condition reads $f(r)/r>\pi^2$, that is, the eigenvalue $\pi^2$ appears at a finite level $r$, while the upper condition remains of the same type as in \cite{WL06}. The price we pay is the additional assumption that $s\mapsto f(s^{1/p})$ is convex (or concave) for some $p$, and the fact that the eigenvalue-type condition is obtained only at one of the two levels, depending on the convexity or concavity of $f(s^{1/p})$. We also mention that, as noted in \cite{WL06}, Li and Han \cite{LH04} obtained the value $\pi^2$ for the Dirichlet problem by means of a generalization of the Leggett--Williams theorem.

The paper is organized as follows. In Section 2 we recall the componentwise compression--expansion fixed point theorem of functional type from \cite{jorge}, together with its version for a single equation, and the two inequalities we need: H\"older's inequality for positive linear functionals and the weighted Jensen inequality. In Section 3 we present the abstract framework and the main results, for a single equation and for systems, where the localization is performed in sets determined by a weighted $L^p$ functional and the supremum norm. Section 4 contains two examples, the Dirichlet problem and the periodic problem, for which all the constants are computed explicitly.

We emphasize that both the linearity of $L^{-1}$ and the eigenvalue-type condition (h2) are essential to our approach. The choice of localization functionals remains an open question for operators with a compact but nonlinear inverse, such as the $p$-Laplacian or the $\phi$-Laplacian, for which Harnack-type inequalities are available (see, e.g., \cite{P12b, IMP15, PR23}). However, at least in the $p$-Laplacian case, the nonlinear versions of the Krein--Rutman theorem due to Nussbaum \cite{Nussbaum1981} and Chang \cite{Chang2014} (see also \cite{Mahadevan2007} and the correction in \cite{Arapostathis2018}), used in \cite[Theorem 5.3]{CuiSun2012} to obtain an existence result under a crossing-eigenvalue condition, suggest that a functional can be constructed such that, on at least one boundary, the required condition takes the form, for example, $f(r)>\lambda_1 r^{p-1}$.

\section{Preliminaries}
\subsection{Abstract fixed point result}
Let $(X_i,|\cdot|_i)$, $i=1,2$, be Banach spaces, let $K_i\subset X_i$ be
cones (closed and convex sets such that $\mathbb{R}_+K\subset K$ and $K\cap (-K)=\{0\}$), and let $r=(r_1,r_2),\, R=(R_1,R_2)\in\mathbb{R}^2,$ $0<r_i<R_i$ $(i=1,2).$
Additionally, let $\gamma_i,\Gamma_i:X_i\to\mathbb{R}_+$ be continuous functionals
satisfying:
\begin{description}

\item[(F1)]
There exist $c_{\gamma_i},c_{\Gamma_i}>0$ such that
\begin{equation*}
c_{\gamma_i}|w|_i\leq \gamma_i(w),
\quad
c_{\Gamma_i}|w|_i\leq \Gamma_i(w),
\quad \text{for all }w\in K_i;
\end{equation*}

\item[(F2)]
One has
\begin{equation*}
\gamma_i(\lambda w)\leq \lambda\gamma_i(w),
\quad
\Gamma_i(\lambda w)\leq \lambda\Gamma_i(w),
\quad \text{for all }\lambda\in[0,1)
\text{ and }w\in K_i.
\end{equation*}
\end{description}

Set
\begin{equation*}
K_{r_i}^{\gamma_i}
:=
\left\{
w\in K_i:\gamma_i(w)<r_i
\right\},
\quad
K_{R_i}^{\Gamma_i}
:=
\left\{
w\in K_i:\Gamma_i(w)<R_i
\right\},
\end{equation*}
and define
\begin{equation*}
K_{rR}^{\gamma,\Gamma}
:=
\left(
K_{R_1}^{\Gamma_1}
\setminus
\overline{K}_{r_1}^{\gamma_1}
\right)
\times
\left(
K_{R_2}^{\Gamma_2}
\setminus
\overline{K}_{r_2}^{\gamma_2}
\right),
\end{equation*}
where we denoted $\gamma=(\gamma_1,\gamma_2), \, \Gamma=(\Gamma_1,\Gamma_2)$.

Our arguments are based on the following componentwise
compression--expansion fixed point theorem, proved in
\cite[Theorem~4.1]{jorge}.

\begin{theorem}
\label{teorema_index}
Assume that $\overline{K}_{r_i}^{\gamma_i}\subset K_{R_i}^{\Gamma_i}$
for $i=1,2$, and let
\begin{equation*}
T=(T_1,T_2):\overline{K}_{rR}^{\gamma,\Gamma}\to K_1\times K_2
\end{equation*}
be a compact mapping such that, for each $i=1,2$, one of the following
two conditions holds in $\overline{K}_{rR}^{\gamma,\Gamma}$:
\begin{description}

\item[(A)]
\begin{list}{}{\setlength{\leftmargin}{2.5em}
               \setlength{\labelwidth}{2em}
               \setlength{\labelsep}{0.5em}}
    \item[(1$^\circ$)]
   $\gamma_i(T_i(u_1,u_2))>r_i$ whenever $\gamma_i(u_i)=r_i$;
\vspace{1mm}
    \item[\quad \quad \,(2$^\circ$)]
  $\Gamma_i(T_i(u_1,u_2))<R_i$ whenever $\Gamma_i(u_i)=R_i$;
\end{list}

\vspace{1.5mm}

\item[(B)]
\begin{list}{}{\setlength{\leftmargin}{2.5em}
               \setlength{\labelwidth}{2em}
               \setlength{\labelsep}{0.5em}}
    \item[(1$^\circ$)]
   $\gamma_i(T_i(u_1,u_2))<r_i$ whenever $\gamma_i(u_i)=r_i$;
\vspace{1mm}
    \item[\quad \quad \,(2$^\circ$)]
    $\Gamma_i(T_i(u_1,u_2))>R_i$ whenever $\Gamma_i(u_i)=R_i$.
\end{list}

\end{description}

Then $T$ has at least one fixed point.
\end{theorem}
The case corresponding to a single equation can be easily derived. 
\begin{corollary}\label{corolar}
Let $(X,|\cdot|_X)$ be a Banach space with $K\subset X$ a cone. Also, let $0<r<R<\infty$ be fixed, and let $\gamma,\Gamma\colon X\to\mathbb{R}_+$ be two continuous functionals such that
\begin{equation}\label{conditia 1}
c_\gamma|w|_X\leq\gamma(w),\qquad c_\Gamma|w|_X\leq\Gamma(w),\qquad \text{for all }w\in K,
\end{equation}
for some $c_\gamma,c_\Gamma>0$, 
\begin{equation}\label{conditia 2}
\gamma(\lambda w)\leq\lambda\gamma(w),\qquad \Gamma(\lambda w)\leq\lambda\Gamma(w),\qquad \text{for all }\lambda\in[0,1)\text{ and }w\in K,
\end{equation}
and \begin{equation}\label{conditia 3}
    \left\{ u\in K \, : \, \gamma(u)\leq r\right\}\subset  \left\{ u\in K \, : \, \Gamma(u)<R\right\}.
\end{equation}
Given $$T\colon \left\{w\in K:\ r\leq\gamma(w),\ \Gamma(w)\leq R\right\}\to K$$  a compact mapping such that one of the following conditions holds:
\begin{description}
\item[(A)] $\gamma(T(u))>r$ whenever $\gamma(u)=r$, and $\Gamma(T(u))<R$ whenever $\Gamma(u)=R$;
\item[(B)] $\gamma(T(u))<r$ whenever $\gamma(u)=r$, and $\Gamma(T(u))>R$ whenever $\Gamma(u)=R$,
\end{description}
then $T$ has at least one fixed point $u\in K$ such that $\gamma(u)>r$ and $\Gamma(u)<R$.
\end{corollary}
For related fixed point results where the norm is replaced by functionals we refer to \cite{LW, AA, AHO, LPRL}.

\subsection{Additional inequalities}
Let $\Omega$ be a bounded domain. In our analysis, we use the following version of H\"older's inequality for positive linear functionals (see \cite[Theorem~4.12]{PPT}).
\begin{lemma}\label{l holder}
Let $A\colon C(\overline{\Omega};\mathbb{R})\to\mathbb{R}$ be a linear functional which is positive, that is, $A(g)\geq 0$ whenever $g\geq 0$. Then, for $p>1$ and $q=p/(p-1)$, one has
\begin{equation*}
A(gk)\leq A(g^p)^{1/p}A(k^q)^{1/q},\quad \text{for all }g,k\in C(\overline{\Omega};\mathbb{R}_+).
\end{equation*}
In particular, taking $k\equiv 1$,
\begin{equation*}
A(g)\leq A(1)^{1-1/p}A(g^p)^{1/p},\quad \text{for all }g\in C(\overline{\Omega};\mathbb{R}_+).
\end{equation*}
\end{lemma}

We shall also use the weighted Jensen inequality (see, e.g., \cite[Theorem~3.3]{rudin}) and its two-dimensional version due to McShane \cite[p.~523]{convex}.
\begin{lemma}\label{l jensen}
Let $\phi\in C(\overline{\Omega};\mathbb{R}_+)$ with $\int_\Omega\phi\,dx=1$.
\begin{description}
\item[(i)] If $\Phi\colon\mathbb{R}_+\to\mathbb{R}$ is convex, then
\begin{equation}\label{jensen}
\Phi\Bigl(\int_\Omega g\,\phi\,dx\Bigr)\leq \int_\Omega \Phi(g)\,\phi\,dx,\quad \text{for all }g\in C(\overline{\Omega};\mathbb{R}_+).
\end{equation}
\item[(ii)] If $\Phi\colon\mathbb{R}_+^2\to\mathbb{R}$ is convex, then
\begin{equation}\label{jensen2}
\Phi\Bigl(\int_\Omega g_1\,\phi\,dx,\ \int_\Omega g_2\,\phi\,dx\Bigr)\leq \int_\Omega \Phi(g_1,g_2)\,\phi\,dx,\quad \text{for all }g_1,g_2\in C(\overline{\Omega};\mathbb{R}_+).
\end{equation}
\end{description}
If $\Phi$ is concave, the above inequalities hold with reversed sign.
\end{lemma}

\section{Main results}

\subsection{Case of a single equation}

Let $\Omega$ be a bounded domain and let $(X,\|\cdot\|_\infty)\subset C(\overline{\Omega};\mathbb{R})$ be a Banach space such that
\begin{equation}\label{X closed}
w\circ(u_1,\ldots,u_m)\in X,\quad \text{for all } m\geq 1,\ u_1,\ldots,u_m\in X \text{ and } w\in C(\mathbb{R}^m;\mathbb{R}).
\end{equation}
Additionally, let $K_+$ be the cone of nonnegative functions from $X$, let $L\colon D(L)\subset X\to X$ be an operator, and consider the equation
\begin{equation}\label{single eq}
Lu=f(u),
\end{equation}
where $f\colon \mathbb{R}\to \mathbb{R}$ is a continuous function with $f\left(\mathbb{R}_+\right)\subset \mathbb{R}_+$.

\medskip

Related to the operator $L$, we assume the following:
\begin{description}
    \item[(h1)] The operator $L$  is invertible with its inverse $L^{-1}$ linear, positive (that is  $L^{-1}(K_+)\subset K_+$) and completely continuous.

        \item[(h2)] There exist $\mathcal{C}>0$ and $\phi\in K_+$ with
    \[
    \int_\Omega \phi\,dx=1
    \]
    such that
    \begin{equation}\label{eigenvalue}
           \int_\Omega L^{-1}h\phi\,dx
    =\mathcal{C}\int_\Omega h\phi\,dx,
    \quad\text{for all }h\in 
K_+.    \end{equation}
\end{description}
Clearly, our problem is equivalent with the fixed point equation in $X$ \begin{equation*}
    u=T(u)
\end{equation*}
where $T\colon X\to X, $ $T=L^ {-1}f$.

For any $p>0$, let us define
\[
\varphi_p(u):=
\left(\int_\Omega 
|u|^p\phi\,dx\right)^{1/p},
\quad u\in X,
\]
and write $\varphi:=\varphi_1$ for simplicity. Next, consider the set \begin{equation*}
    K:=\overline{\left \{L^{-1}h\, : \, h\in  K_+\right\}}^{\|\cdot\|_\infty},
\end{equation*} 
and observe that it is  closed, convex, $\mathbb{R}_+K\subset K$ and $K\cap (-K)=\{0\}$,  so it is a cone.

Before we present the main result of this section, we also require the following additional conditions.
\begin{description}
    \item[(h3)] There exists $\mathcal{C}_H>0$ such that
    \[
    \varphi_p(u)\ge \mathcal{C}_H\|u\|_\infty,
    \quad\text{for all }u\in K. 
    \]
    \item[(h4)] There exists $\psi_H\in K_+\setminus\{0\}$ such that \begin{equation*}
    u\geq \psi _H\|u\|_\infty,  \quad\text{for all }u\in K.
\end{equation*}
\end{description}
Let us make some remarks regarding the imposed conditions.
\begin{remark}
(1$^\circ$)
If relation \eqref{eigenvalue} holds for all $h\in X$, then
the bounded linear functional
\[
u\mapsto \int_\Omega u\phi\,dx
\]
is a normalized eigenvector of the adjoint $(L^{-1})^*$
corresponding to the eigenvalue $\mathcal{C}$.
Indeed, by the definition of $(L^{-1})^*$ and \eqref{eigenvalue},
\[
\mathcal{C}\varphi(h)
=\varphi(L^{-1}h)
=\bigl((L^{-1})^*\varphi\bigr)(h),
\quad\text{for all }h\in C(\overline{\Omega};\mathbb{R}).
\]
Note that the adjoint exists since $L^{-1}$ is linear and bounded
(see, for example, \cite[Section 2.6]{brezis}).

(2$^\circ$) Conditions (h3) and (h4) are Harnack-type inequalities. In applications,
(h3) often follows from (h4). However, it is
convenient to state (h3) separately, since it may hold with a better
constant $C_H$ than the one obtained from (h4).

\end{remark}

In the subsequent, we present our main result of this section. First, let us introduce the following auxiliary functions: for any $\tau>0$, set 
\begin{equation*}
\underline{f}_\tau(x):=\min_{s\in[\tau\psi_H(x),\,\tau]}f(s),
\end{equation*}
and \begin{equation*}
    \overline{f}_\tau(x):=\max_{s\in[\tau\psi_H(x),\,\tau]}f(s).
\end{equation*}
Since $f$ is continuous and $\psi_H\in K_+$ with $\psi_H\leq 1$ by (h4), relation  \eqref{X closed} implies immediately that $\underline{f}_\tau,\overline{f}_\tau\in K_+$. Moreover, if $u\in K$ and $\|u\|_\infty=\tau$, then by (h4) one has $\tau\psi_H\leq u\leq \tau$, so
\begin{equation}\label{f sub sup}
\underline{f}_\tau\leq f(u)\leq \overline{f}_\tau .
\end{equation}

\begin{theorem}\label{t main}
    Assume that (h1)-(h4) hold for some $p>0$, and let $r,R>0$ be such that $r<\mathcal{C}_H R$.
    Additionally, suppose that one of the following conditions holds: 
    \begin{description}
        \item[(a) (compression, convex)] One has $p\geq 1$, the mapping $s\mapsto f(s^{1/p})$ is convex, and
\begin{equation*}
\mathcal{C}f(r)>r \quad \text{ and }\quad \|L^{-1}\overline{f}_R\|_\infty<R .
\end{equation*}
\item[(b) (expansion, convex)] One has $p\geq 1$, the mapping $s\mapsto f(s^{1/p})$ is convex, and
\begin{equation*}
\|L^{-1}\overline{f}_r\|_\infty<r  \quad \text{ and }\quad \mathcal{C}f(R)>R .
\end{equation*}
\item[(c) (compression, concave)] One has $0<p\leq 1$, the mapping $s\mapsto f(s^{1/p})$ is concave, and
\begin{equation*}
\|L^{-1}\underline{f}_r\|_\infty>r \quad \text{ and }\quad \mathcal{C}f(R)<R .
\end{equation*}
\item[(d) (expansion, concave)] One has $0<p\leq 1$, the mapping $s\mapsto f(s^{1/p})$ is concave, and
\begin{equation*}
\mathcal{C}f(r)<r \quad \text{ and }\quad \|L^{-1}\underline{f}_R\|_\infty>R .
\end{equation*}
    \end{description}
Then equation \eqref{single eq} has a solution $u\in K$ with $\varphi_p(u)>r$ and $\|u\|_\infty<R$ in cases (a), (d), and with $\|u\|_\infty>r$ and $\varphi_p(u)<R$ in cases (b), (c).
\end{theorem}

\begin{proof}
By (h1), $T$ is completely continuous, and it is immediate to see that $T(K)\subset K$. 
We aim to apply Corollary \ref{corolar} with the functionals $\gamma$ and $\Gamma$
chosen to be either $\varphi_p$ or $\|\cdot\|_\infty$. Clearly, both
satisfy \eqref{conditia 1} and \eqref{conditia 2}.
If $\gamma=\varphi_p$ and $\Gamma=\|\cdot\|_\infty$, then (h4) gives
\begin{equation*}
    \|u\|_\infty \leq \frac{1}{\mathcal{C}_H}\varphi_p(u),
    \quad \text{for all }u\in K,
\end{equation*}
so \eqref{conditia 3} holds. Similarly, if $\gamma=\|\cdot\|_\infty$
and $\Gamma=\varphi_p$, then
\begin{equation*}
    \varphi_p(u)\leq \|u\|_\infty,
    \quad \text{for all }u\in K,
\end{equation*}
so condition \eqref{conditia 3} holds in this case as well. Consequently, we only need to verify
either (A) or (B).

\medskip

\textit{(a)} Let $\gamma=\varphi_p$ and $\Gamma=\|\cdot\|_\infty$. We aim to show that condition (A) holds.

For any $u\in K$  such that $\varphi_p(u)=r$,
by (h2) and the  monotonicity of the $L^p$-means with respect to $p$ (see, e.g., \cite[Proposition~6.12]{folland}), one has (recall that $p\geq 1$)
\begin{equation*}
\varphi_p(T(u))=\varphi_p(L^{-1}f(u))\geq \varphi(L^{-1}f(u))=\mathcal{C}\varphi(f(u)).
\end{equation*}
Since the mapping $s\mapsto f(s^{1/p})$ is convex, using the weighted Jensen inequality, we estimate
\begin{equation*}
\mathcal{C}\varphi(f(u))\geq \mathcal{C} f\left(\varphi_p(u)\right)=\mathcal{C}f(r),
\end{equation*}
so
\begin{equation*}
\varphi_p(T(u))\geq \mathcal{C}f(r)>r.
\end{equation*}
Let now $u\in K$ satisfy $\|u\|_\infty=R$. By \eqref{f sub sup}, $f(u)\leq\overline{f}_R$, and since $L^{-1}$ is positive, we obtain
\begin{equation*}
\|T(u)\|_\infty=\|L^{-1}f(u)\|_\infty\leq \|L^{-1}\overline{f}_R\|_\infty<R .
\end{equation*}
Therefore, condition (A) is satisfied.

\medskip

\textit{(b)} For  $\gamma=\|\cdot\|_\infty$ and $\Gamma=\varphi_p$, we show that condition (B) is satisfied. If $u\in K$ and $\|u\|_\infty=r$, then, as in case (a), \eqref{f sub sup} and the positivity of $L^{-1}$ yields
\begin{equation*}
    \|T(u)\|_\infty\leq \|L^{-1}\overline{f}_r\|_\infty<r .
\end{equation*}
If $u\in K$ and $\varphi_p(u)=R$, then, by (h2) and the weighted Jensen inequality,
\begin{equation*}
    \varphi_p(T(u))\geq \varphi(T(u))=\mathcal{C}\varphi(f(u))\geq \mathcal{C} f(\varphi_p(u))=\mathcal{C}f(R)>R.
\end{equation*}
Thus, condition (B)  holds.

\medskip

\textit{(c)}  Set $\gamma=\|\cdot\|_\infty$ and $\Gamma=\varphi_p$, and show that  condition (A) holds.
For $u\in K$ with $\|u\|_\infty=r$, from \eqref{f sub sup} we have $f(u)\geq \underline{f}_r$, whence
\begin{equation*}
\|T(u)\|_\infty\geq \|L^{-1}\underline{f}_r\|_\infty>r .
\end{equation*}
For any $u\in K$ satisfying $\varphi_p(u)=R$, since $p\leq 1$ and $s\mapsto f(s^{1/p})$ is concave, (h2), the monotonicity of the $L^p$-means and the weighted Jensen inequality (with reversed inequality sign) imply
\begin{equation*}
\varphi_p(T(u))\leq \varphi(T(u))=\mathcal{C}\varphi(f(u))\leq \mathcal{C} f(\varphi_p(u))=\mathcal{C}f(R)<R.
\end{equation*}

\medskip

\textit{(d)} Performing the same estimates as in case (c) with  $\gamma=\varphi_p$ and $\Gamma=\|\cdot\|_\infty$, one obtains $\varphi_p(T(u))\leq \mathcal{C}f(r)<r$ whenever $\varphi_p(u)=r$, and $\|T(u)\|_\infty\geq \|L^{-1}\underline{f}_R\|_\infty>R$ whenever $\|u\|_\infty=R$. Thus, condition (B)  holds.

The conclusion now follows from Corollary \ref{corolar} in each one of the above four cases.
\end{proof}
\begin{remark}
    Note that in cases (a) and (d) we applied Corollary \ref{corolar} to the conical set $K_{rR}^{\varphi_p,\|\cdot\|_\infty}$, while in cases (b) and (c) to the set $K_{rR}^{\|\cdot\|_\infty,\varphi_p}$. The reason was to make use of Jensen's inequality in each case, which yields
cleaner conditions on the nonlinearity.
\end{remark}
If one intends to obtain a solution within the conical set $K_{rR}^{\varphi_p, \varphi_p}$, it is convenient to use the following Schur type inequality. For further examples and variants on the Schur inequality, we send to \cite{schur}.
\begin{lemma}\label{l schur}
For $p\geq 1$, one has
\begin{equation}\label{schur}
\varphi_p(L^{-1}h)\leq \mathcal{C}^{1/p}\|L^{-1}1\|_\infty^{1-1/p}\,\varphi_p(h),\quad \text{ for all }h\in K_+ .
\end{equation}
\end{lemma}
\begin{proof}
From Lemma \ref{l holder}, we have
\begin{equation*}
L^{-1}h(x)\leq \bigl(L^{-1}1(x)\bigr)^{1-1/p}\bigl(L^{-1}(h^p)(x)\bigr)^{1/p},\quad \text{ for all }h\in K_+,\ x\in\overline{\Omega} .
\end{equation*}
Raising to the power $p$, multiplying by $\phi$, integrating over $\Omega$ and using (h2), one obtains
\begin{equation*}
\varphi_p(L^{-1}h)^p\leq \|L^{-1}1\|_\infty^{p-1}\int_\Omega L^{-1}(h^p)\,\phi\,dx=\|L^{-1}1\|_\infty^{p-1}\,\mathcal{C}\,\varphi_p(h)^p,
\end{equation*}
as wished.
\end{proof}

Denote $C_S:=\mathcal{C}^{1/p}\|L^{-1}1\|_\infty^{1-1/p}$, and for $\tau>0$, consider the function $\widetilde{f}_\tau\colon\overline{\Omega}\to\mathbb{R}_+$,
\begin{equation*}
\widetilde{f}_\tau(x):=\max_{s\in[\tau\psi_H(x),\,\tau/\mathcal{C}_H]}f(s),\qquad x\in\overline{\Omega}.
\end{equation*}
Clearly, $\widetilde{f}_\tau\in K_+$ and $\overline{f}_\tau\leq\widetilde{f}_\tau$.
\begin{theorem}\label{t phi phi}
Assume that (h1)-(h4) hold for some $p\geq 1$, the mapping $s\mapsto f(s^{1/p})$ is convex, and let $0<r<R$. Additionally, suppose that one of the following conditions holds:
\begin{description}
\item[(a) (compression)]
\begin{equation*}
\mathcal{C}f(r)>r \quad \text{ and }\quad C_S\,\varphi_p\bigl(\widetilde{f}_R\bigr)<R ;
\end{equation*}
\item[(b) (expansion)]
\begin{equation*}
C_S\,\varphi_p\bigl(\widetilde{f}_r\bigr)<r \quad \text{ and }\quad \mathcal{C}f(R)>R .
\end{equation*}
\end{description}
Then equation \eqref{single eq} has a solution $u\in K$ with $r<\varphi_p(u)<R$.
\end{theorem}

\begin{proof}
We apply Corollary \ref{corolar} with $\gamma=\Gamma=\varphi_p$. Condition \eqref{conditia 1} follows from (h3), \eqref{conditia 2} is immediate, and \eqref{conditia 3} holds since $r<R$.

Let $u\in K$ with $\varphi_p(u)=\rho$, where $\rho\in\{r,R\}$. Since $p\geq 1$, the monotonicity of the $L^p$-means, (h2) and the weighted Jensen inequality imply
\begin{equation*}
\varphi_p(T(u))=\varphi_p(L^{-1}f(u))\geq \varphi\bigl(L^{-1}f(u)\bigr)=\mathcal{C}\varphi(f(u))\geq \mathcal{C}f(\varphi_p(u))=\mathcal{C}f(\rho).
\end{equation*}
On the other hand, by (h3), (h4) and $\varphi_p(u)\leq\|u\|_\infty$, we have
\begin{equation*}
\rho\,\psi_H(x)\leq \|u\|_\infty\psi_H(x)\leq u(x)\leq \|u\|_\infty\leq \rho/\mathcal{C}_H ,\quad \text{for all }x\in\overline{\Omega},
\end{equation*}
so $f(u)\leq \widetilde{f}_\rho$. Since $\varphi_p$ is nondecreasing on $K_+$, Lemma \ref{l schur} ensures that
\begin{equation*}
\varphi_p(T(u))\leq C_S\,\varphi_p(f(u))\leq C_S\,\varphi_p\bigl(\widetilde{f}_\rho\bigr).
\end{equation*}
Hence, in case (a), $\varphi_p(T(u))>r$ whenever $\varphi_p(u)=r$ and $\varphi_p(T(u))<R$ whenever $\varphi_p(u)=R$, that is, condition (A) holds; similarly, condition (B) holds in case (b). The conclusion follows from Corollary \ref{corolar}.
\end{proof}
\subsection{Case of systems}

Consider the system
\begin{equation}\label{system}
\begin{cases}
Lu_1=f_1(u_1,u_2),\\
Lu_2=f_2(u_1,u_2),
\end{cases}
\end{equation}
where $L$ satisfies (h1), (h2) and (h4), with $\mathcal{C}$, $\phi$, $\psi_H$ and $K$ as in the previous subsection, and $f_i\colon\mathbb{R}^2\to\mathbb{R}$ are continuous functions with $f_i(\mathbb{R}_+^2)\subset\mathbb{R}_+$, $i=1,2$. We also assume that (h3) holds for two exponents $p_1,p_2>0$, with the corresponding constants denoted by $\mathcal{C}_H^1$, $\mathcal{C}_H^2$. Additionally, consider the functionals
\begin{equation*}
\varphi_{p_i}(u):=\left(\int_\Omega|u|^{p_i}\phi\,dx\right)^{1/p_i},\qquad i=1,2 .
\end{equation*}
Clearly, \eqref{system} is equivalent to the fixed point problem $u=T(u)$ in $X\times X$, where
$$T=(T_1,T_2),\qquad T_i(u_1,u_2)=L^{-1}f_i(u_1,u_2),\quad i=1,2.$$

Fix $0<r_i<R_i$ with $r_i<\mathcal{C}_H^iR_i$ $(i=1,2)$.
Before stating the main result of this subsection, we introduce the following auxiliary functions: for $\tau>0$, let
\begin{align*}
\underline{f}_{1,\tau}(x)&:=\min\Bigl\{f_1(t,s):\ t\in[\tau\psi_H(x),\tau],\ s\in\Bigl[r_2\psi_H(x),\frac{R_2}{\mathcal{C}_H^2}\Bigr]\Bigr\},\\
\overline{f}_{1,\tau}(x)&:=\max\Bigl\{f_1(t,s):\ t\in[\tau\psi_H(x),\tau],\ s\in\Bigl[r_2\psi_H(x),\frac{R_2}{\mathcal{C}_H^2}\Bigr]\Bigr\},
\end{align*}
and similarly $\underline{f}_{2,\tau}$, $\overline{f}_{2,\tau}$, with the roles of the two variables interchanged. Clearly,  $\underline{f}_{i,\tau},\overline{f}_{i,\tau}\in K_+$ by \eqref{X closed}.

\begin{theorem}\label{t system}
 Assume that, for each $i=1,2$, one of the following conditions holds:
\begin{description}
    \item[(a)(i) (compression, convex)] One has $p_i\geq 1$, the mapping $(t,s)\mapsto f_i(t^{1/p_1},s^{1/p_2})$ is convex on $\mathbb{R}_+^2$,
\begin{equation*}
\|L^{-1}\overline{f}_{i,R_i}\|_\infty<R_i,
\end{equation*}
and
\begin{align*}
\mathcal{C}\min_{s\in[\mathcal{C}_H^2 r_2,\,R_2]}f_1(r_1,s)&>r_1\quad \text{ if } i=1,\\
\mathcal{C}\min_{t\in[\mathcal{C}_H^1 r_1,\,R_1]}f_2(t,r_2)&>r_2\quad \text{ if } i=2 ;
\end{align*}
\item[(b)(i) (expansion, convex)] One has $p_i\geq 1$, the mapping $(t,s)\mapsto f_i(t^{1/p_1},s^{1/p_2})$ is convex on $\mathbb{R}_+^2$,
\begin{equation*}
\|L^{-1}\overline{f}_{i,r_i}\|_\infty<r_i,
\end{equation*}
and
\begin{align*}
\mathcal{C}\min_{s\in[\mathcal{C}_H^2 r_2,\,R_2]}f_1(R_1,s)&>R_1\quad \text{ if } i=1,\\
\mathcal{C}\min_{t\in[\mathcal{C}_H^1 r_1,\,R_1]}f_2(t,R_2)&>R_2\quad \text{ if } i=2 ;
\end{align*}
\item[(c)(i) (compression, concave)] One has $0<p_i\leq 1$, the mapping $(t,s)\mapsto f_i(t^{1/p_1},s^{1/p_2})$ is concave on $\mathbb{R}_+^2$,
\begin{equation*}
\|L^{-1}\underline{f}_{i,r_i}\|_\infty>r_i,
\end{equation*}
and
\begin{align*}
\mathcal{C}\max_{s\in[\mathcal{C}_H^2 r_2,\,R_2]}f_1(R_1,s)&<R_1\quad \text{ if } i=1,\\
\mathcal{C}\max_{t\in[\mathcal{C}_H^1 r_1,\,R_1]}f_2(t,R_2)&<R_2\quad \text{ if } i=2 ;
\end{align*}
\item[(d)(i) (expansion, concave)] One has $0<p_i\leq 1$, the mapping $(t,s)\mapsto f_i(t^{1/p_1},s^{1/p_2})$ is concave on $\mathbb{R}_+^2$,
\begin{equation*}
\|L^{-1}\underline{f}_{i,R_i}\|_\infty>R_i,
\end{equation*}
and
\begin{align*}
\mathcal{C}\max_{s\in[\mathcal{C}_H^2 r_2,\,R_2]}f_1(r_1,s)&<r_1\quad \text{ if } i=1,\\
\mathcal{C}\max_{t\in[\mathcal{C}_H^1 r_1,\,R_1]}f_2(t,r_2)&<r_2\quad \text{ if } i=2 .
\end{align*} 
\end{description}
Then system \eqref{system} has a solution $(u_1,u_2)\in K\times K$ such that, for $i=1,2$, $\varphi_{p_i}(u_i)>r_i$ and $\|u_i\|_\infty<R_i$ if (a)(i) or (d)(i) holds, and $\|u_i\|_\infty>r_i$ and $\varphi_{p_i}(u_i)<R_i$ if (b)(i) or (c)(i) holds.
\end{theorem}

\begin{proof}
We aim to apply Theorem \ref{teorema_index} with $K_1=K_2=K$. Similar to the case of a single equation, we immediately see that $T$ is completely continuous and $T(K\times K)\subset K\times K$. Moreover, $\overline{K}_{r_i}^{\gamma_i}\subset K_{R_i}^{\Gamma_i}$ and conditions (F1), (F2) hold for each $i=1,2$, with the functionals $\gamma_i$ and $\Gamma_i$ chosen to be either $\varphi_{p_i}$ or $\|\cdot\|_\infty$. Thus, we only need to verify that, for each $i=1,2$, either both conditions in (A) or both conditions in (B) are satisfied.

\medskip

Before treating the four cases, we establish several useful inequalities. Note that for each $u_i\in K$ such that $\|u_i\|_\infty\geq r_i$ and $\varphi_{p_i}(u_i)\leq R_i$, by (h3), (h4) and $\varphi_{p_i}\leq\|\cdot\|_\infty$, one easily sees that
\begin{equation}\label{ranges}
r_i\,\psi_H\leq u_i\leq \frac{R_i}{\mathcal{C}_H^i}
\quad\text{ and }\quad
\varphi_{p_i}(u_i)\in[\mathcal{C}_H^i r_i,\,R_i].
\end{equation}
In particular, we have
\begin{align*}
r_i\,\psi_H\leq u_i\leq r_i
\quad\text{ and }\quad
\varphi_{p_i}(u_i)\in[\mathcal{C}_H^i r_i,\,r_i]
&\quad\text{ whenever }\quad \|u_i\|_\infty=r_i,\\
R_i\,\psi_H\leq u_i\leq \frac{R_i}{\mathcal{C}_H^i}
&\quad\text{ whenever }\quad \varphi_{p_i}(u_i)=R_i.
\end{align*}
Similarly, for any $u_i\in K$ satisfying $\varphi_{p_i}(u_i)\geq r_i$ and $\|u_i\|_\infty\leq R_i$, one has
\begin{equation*}
r_i\,\psi_H\leq u_i\leq R_i
\quad\text{ and }\quad
\varphi_{p_i}(u_i)\in[r_i,\,R_i],
\end{equation*}
so \eqref{ranges} holds in this case as well. Additionally,
\begin{align}\label{range bound}
r_i\,\psi_H\leq u_i\leq \frac{r_i}{\mathcal{C}_H^i}
&\quad\text{ whenever }\quad \varphi_{p_i}(u_i)=r_i,\\
R_i\,\psi_H\leq u_i\leq R_i
\quad\text{ and }\quad
\varphi_{p_i}(u_i)\in[\mathcal{C}_H^i R_i,\,R_i] \nonumber
&\quad\text{ whenever }\quad \|u_i\|_\infty=R_i.
\end{align}

\medskip

We now verify the required conditions for $i=1$ (the case $i=2$ is analogous). In what follows, $(u_1,u_2)\in\overline{K}_{rR}^{\gamma,\Gamma}$. 

\medskip

\textit{(a)(1)} We take $\gamma_1=\varphi_{p_1}$ and $\Gamma_1=\|\cdot\|_\infty$. We verify that conditions (A)(1$^\circ$) and (A)(2$^\circ$) are satisfied (compression case). Let $\varphi_{p_1}(u_1)=r_1$. Since $p_1\geq 1$, the monotonicity of the $L^p$-means and (h2) yields
\begin{equation*}
\varphi_{p_1}(T_1(u_1,u_2))
\geq \int_\Omega L^{-1}f_1(u_1,u_2)\,\phi\,dx
=\mathcal{C}\int_\Omega f_1(u_1,u_2)\,\phi\,dx .
\end{equation*}
Since the mapping $(x,y)\mapsto f_1(x^{1/p_1},y^{1/p_2})$ is convex, the weighted Jensen inequality applied to $(u_1^{p_1},u_2^{p_2})$ implies
\begin{equation*}
\mathcal{C}\int_\Omega f_1(u_1,u_2)\,\phi\,dx
\geq \mathcal{C} f_1\bigl(\varphi_{p_1}(u_1),\varphi_{p_2}(u_2)\bigr)
=\mathcal{C} f_1\bigl(r_1,\varphi_{p_2}(u_2)\bigr),
\end{equation*}
so, by \eqref{ranges},
\begin{equation*}
\varphi_{p_1}(T_1(u_1,u_2))\geq \mathcal{C}\min_{y\in[\mathcal{C}_H^2 r_2,\,R_2]}f_1(r_1,y)>r_1 .
\end{equation*}
Let now $\|u_1\|_\infty=R_1$. Note that from  \eqref{range bound} and \eqref{ranges} we have  $f_1(u_1,u_2)\leq\overline{f}_{1,R_1}$. Since $L^{-1}$ is positive,
\begin{equation*}
\|T_1(u_1,u_2)\|_\infty=\|L^{-1}f_1(u_1,u_2)\|_\infty\leq \|L^{-1}\overline{f}_{1,R_1}\|_\infty<R_1 .
\end{equation*}
Thus, condition (A) holds for $i=1$.

\medskip

\textit{(b)(1)} We take $\gamma_1=\|\cdot\|_\infty$ and
$\Gamma_1=\varphi_{p_1}$ and verify conditions (B)(1$^\circ$)
and (B)(2$^\circ$) (expansion case).

Performing the same estimates as above, we obtain
\begin{equation*}
\|T_1(u_1,u_2)\|_\infty
\leq \|L^{-1}\overline{f}_{1,r_1}\|_\infty<r_1
\quad\text{whenever }\|u_1\|_\infty=r_1.
\end{equation*}
If $\varphi_{p_1}(u_1)=R_1$, then
\begin{align*}
\varphi_{p_1}(T_1(u_1,u_2))
&\geq \int_\Omega L^{-1}f_1(u_1,u_2)\,\phi\,dx
=\mathcal{C}\int_\Omega f_1(u_1,u_2)\,\phi\,dx\\
&\geq \mathcal{C}f_1\bigl(R_1,\varphi_{p_2}(u_2)\bigr)\geq \mathcal{C}\min_{y\in[\mathcal{C}_H^2 r_2,\,R_2]}
f_1(R_1,y)\\&>R_1.
\end{align*}
This shows that condition (B) holds for $i=1$.

\medskip

\textit{(c)(1)} Let $\gamma_1=\|\cdot\|_\infty$ and $\Gamma_1=\varphi_{p_1}$, and verify that (A)(1$^\circ$) and (A)(2$^\circ$)  hold. If $\|u_1\|_\infty=r_1$ we have $f_1(u_1,u_2)\geq\underline{f}_{1,r_1}$, so
\begin{equation*}
\|T_1(u_1,u_2)\|_\infty\geq \|L^{-1}\underline{f}_{1,r_1}\|_\infty>r_1 .
\end{equation*}
As in the above cases, for any $\varphi_{p_1}(u_1)=R_1$,  using (h2) and Jensen's inequality for the concave function $(t,s)\mapsto f_1(t^{1/p_1},s^{1/p_2})$, we obtain
\begin{align*}
\varphi_{p_1}(T_1(u_1,u_2))
&\leq \int_\Omega L^{-1}f_1(u_1,u_2)\,\phi\,dx
=\mathcal{C}\int_\Omega f_1(u_1,u_2)\,\phi\,dx\\&
\leq \mathcal{C} f_1\bigl(R_1,\varphi_{p_2}(u_2)\bigr)
\leq \mathcal{C}\max_{y\in[\mathcal{C}_H^2 r_2,\,R_2]}f_1(R_1,y)\\&<R_1,
\end{align*}
whence condition (A) is verified.

\medskip

\textit{(d)(1)} For $\gamma_1=\varphi_{p_1}$ and $\Gamma_1=\|\cdot\|_\infty$, we verify conditions (B)(1$^\circ$) and (B)(2$^\circ$). Let $\varphi_{p_1}(u_1)=r_1$. Since $p_1\leq 1$, we have
\begin{equation*}
\varphi_{p_1}(T_1(u_1,u_2))
\leq \int_\Omega L^{-1}f_1(u_1,u_2)\,\phi\,dx
=\mathcal{C}\int_\Omega f_1(u_1,u_2)\,\phi\,dx,
\end{equation*}
so by means of the weighted Jensen inequality, one has
\begin{equation*}
\mathcal{C}\int_\Omega f_1(u_1,u_2)\,\phi\,dx
\leq \mathcal{C} f_1\bigl(r_1,\varphi_{p_2}(u_2)\bigr)
\leq \mathcal{C}\max_{y\in[\mathcal{C}_H^2 r_2,\,R_2]}f_1(r_1,y)<r_1 .
\end{equation*}
Let now $\|u_1\|_\infty=R_1$. Then, $f_1(u_1,u_2)\geq\underline{f}_{1,R_1}$ and hence
\begin{equation*}
\|T_1(u_1,u_2)\|_\infty\geq \|L^{-1}\underline{f}_{1,R_1}\|_\infty>R_1 .
\end{equation*}

Therefore, for each $i=1,2$, either both conditions in (A) or both
conditions in (B) hold, so Theorem \ref{teorema_index} ensures that
$T$ has a fixed point $(u_1,u_2)\in\overline{K}_{rR}^{\gamma,\Gamma}$.
\end{proof}
\begin{remark}
In Theorem \ref{t system} the same operator $L$ appears in both equations. This is used in the Jensen step: the estimate for the $i$-th component is performed with the weight $\phi$ from (h2), and the second argument obtained after applying Jensen's inequality is $\varphi_{p_j}(u_j)$ $(j\neq i)$. If the two equations involve different operators $L_1,L_2$ satisfying (h1)--(h4) with weights $\phi_1,\phi_2$, then the Jensen step for the $i$-th component is performed with the weight $\phi_i$, and the second argument becomes $\bigl(\int_\Omega u_j^{p_j}\phi_i\,dx\bigr)^{1/p_j}$, which is not the functional $\varphi_{p_j}(u_j)$ defined with $\phi_j$. In that case, one can only use the pointwise bounds $r_j\psi_H^j\leq u_j\leq R_j/\mathcal{C}_H^j$, which lead to the interval $\bigl[r_j\bigl(\int_\Omega(\psi_H^j)^{p_j}\phi_i\,dx\bigr)^{1/p_j},\,R_j/\mathcal{C}_H^j\bigr]$ in place of $[\mathcal{C}_H^j r_j,\,R_j]$, with less precise constants. Theorem \ref{t system} remains valid, with the same proof, for different operators $L_1,L_2$ that share the same function $\phi$ in (h2).
\end{remark}

\section{Examples}
\begin{example}[Dirichlet problem]
Let $\Omega=(0,1)$, $X=C[0,1]$, $D(L)=\{u\in C^2[0,1]:\ u(0)=u(1)=0\}$ and $Lu=-u''$. Then
\begin{equation*}
L^{-1}h(x)=\int_0^1G(x,y)h(y)\,dy,\qquad G(x,y)=\begin{cases}
    x(1-y),\text{ if }x<y\\
    y(1-x), \text{ if }x\ge y.
\end{cases}
\end{equation*}
 If we set
\begin{equation*}
\phi(x)=\frac{\pi}{2}\sin\pi x,\qquad \mathcal{C}=\frac{1}{\pi^2},
\end{equation*}
then $\int_0^1L^{-1}h\,\phi\,dx=\int_0^1 h\,L^{-1}\phi\,dx$ and $L^{-1}\phi=\phi/\pi^2$. From $G(x,y)\geq x(1-x)\,y(1-y)$ and $\max_{x}G(x,y)=y(1-y)$, for $h\in K_+$ and $u=L^{-1}h$ we obtain
\begin{equation*}
u(x)\geq x(1-x)\int_0^1y(1-y)h(y)\,dy\geq x(1-x)\|u\|_\infty ,
\end{equation*}
so (h4) holds with $\psi_H(x)=x(1-x)$. Moreover, since $\sin\pi y\geq 2y(1-y)$ on $[0,1]$,
\begin{equation*}
\varphi(u)=\frac{1}{\pi^2}\cdot\frac{\pi}{2}\int_0^1h\sin\pi y\,dy\geq\frac{1}{\pi}\int_0^1y(1-y)h(y)\,dy\geq\frac{1}{\pi}\|u\|_\infty ,
\end{equation*}
and $\varphi_p\geq\varphi$ for $p\geq1$, so (h3) holds with $\mathcal{C}_H=1/\pi$ for every $p\geq 1$. Finally, $\|L^{-1}1\|_\infty=1/8$, whence $C_S=\pi^{-2/p}\,8^{-(1-1/p)}$.

Thus, for $p\geq1$ and $s\mapsto f(s^{1/p})$ convex, condition (a) of Theorem \ref{t main} reads as
\begin{equation*}
f(r)>\pi^2 r\quad\text{ and }\quad \Bigl\|\int_0^1G(\cdot,y)\max_{[Ry(1-y),\,R]}f\,dy\Bigr\|_\infty<R.
\end{equation*}
\end{example}

\begin{example}[Periodic problem]
Let $\omega>0$, $\Omega=(0,\omega)$ and
\begin{equation*}
X:=\left\{u\in C[0,\omega]:\ u(0)=u(\omega)\right\}
\end{equation*}be the space of continuous $\omega$-periodic functions, $a\in C_\omega$ with $a>0$, and $Lu=u'+a(t)u$.  Then,  the inverse of $L$ is given by (see, e.g., \cite{precup,Wang2004}),
\begin{equation*}
L^{-1}h(t)=\int_t^{t+\omega}\frac{e^{\int_t^s a(\tau)\,d\tau}}{e^{\int_0^\omega a(\tau)d\tau}-1}\,h(s)\,ds, \quad (h\in C_\omega).
\end{equation*}
We now look for $\phi\in K_+=C_\omega(\mathbb{R};
\mathbb{R}_+)$ such that (h2) holds. 
Performing simple computations, for any $h\in X$, we obtain \begin{align*}
\int_0^\omega h(t)\phi(t)dt &=\int_0^\omega \bigl(u'(t)+a(t)u(t)\bigr)\phi(t)\,dt
\\&=\int_0^\omega \bigl(u(t)e^{\int_0^t a(\tau)d\tau}\bigr)'\,\phi(t)e^{-\int_0^t a(\tau)d\tau}\,dt
\\&=-\int_0^\omega u(t)e^{\int_0^t a(\tau)d\tau}\bigl(\phi(t)e^{-\int_0^t a(\tau)d\tau}\bigr)'\,dt
\\&=\int_0^\omega u(t)\bigl(a(t)\phi(t)-\phi'(t)\bigr)\,dt .
\end{align*}
Choosing $\alpha\in \mathbb{R}$ so that \begin{equation*}
    a\phi-\phi'=\alpha\phi, 
\end{equation*}
we obtain \begin{equation*}
    \phi(t)=e^{\int_0^t a(\tau)d\tau-\bar a t},
\end{equation*}
where we denoted
\begin{equation*}
\bar a:=\frac1\omega\int_0^\omega a(s)\,ds .
\end{equation*}
Since we need $\phi$ to be normalized (i.e., $\int_0^\omega\phi\,dt=1$), we take
\begin{equation*}
\phi(t):=\frac{e^{\int_0^t a(\tau)\,d\tau-\bar a t}}{\int_0^\omega e^{\int_0^s a(\tau)\,d\tau-\bar a s}\,ds},
\end{equation*}
so (h2) holds with $\mathcal{C}=\frac{1}{\bar a}$.

\medskip

Note that it suffices to verify (h3) and (h4) for $u=L^{-1}h$ with $h\in K_+$ since the inequalities  extend to all $u\in K$ by density.

Let $h\in K_+$.
We easily derive  \begin{equation*}
    L^{-1}h(t)\geq e^ {-\omega \bar a}\|L^{-1}h\|_\infty,
\end{equation*}
hence $\psi_H\equiv e^ {-\omega \bar a}\in K_+\setminus \{0\}$. 
To estimate $\mathcal{C}_H$, set $u:=L^{-1}h$ and let $t_M$ be such that
$u(t_M)=\|u\|_\infty$. Using  $u'+au=h\geq 0$, we have
\begin{equation*}
\frac{d}{dt}\left[u(t)\exp\left(\int_{t_M}^t a(\tau)\,d\tau\right)\right]
=h(t)\exp\left(\int_{t_M}^t a(\tau)\,d\tau\right)\geq 0,
\end{equation*}
so, for every $t\in[t_M,t_M+\omega]$,
\begin{equation}\label{per lower}
u(t)\geq u(t_M)\exp\left(-\int_{t_M}^t a(\tau)\,d\tau\right)
=\|u\|_\infty\exp\left(-\int_{t_M}^t a(\tau)\,d\tau\right).
\end{equation}
From the $\omega$-periodicity of $u$ and $\phi$, for any $p>0$ we obtain
\begin{align*}
\varphi_p(u)^p
&=\int_{t_M}^{t_M+\omega}u(t)^p\phi(t)\,dt
\\&\geq \|u\|_\infty^p\int_{t_M}^{t_M+\omega}\exp\left(-p\int_{t_M}^t a(\tau)\,d\tau\right)\phi(t)\,dt
\\&\geq \widetilde C(p)^p\,\|u\|_\infty^p ,
\end{align*}
where
\begin{equation*}
\widetilde C(p):=\min_{\sigma\in[0,\omega]}\left(\int_\sigma^{\sigma+\omega}\exp\left(-p\int_\sigma^t a(\tau)\,d\tau\right)\phi(t)\,dt\right)^{1/p}>0 .
\end{equation*}
Thus, (h3) holds with
$\mathcal{C}_H=\widetilde C(p)$.

With the constants chosen above, for example condition (a) of Theorem \ref{t main}   reads as
\begin{equation*}
f(r)>\bar a\,r\quad\text{ and }\quad \|L^{-1}1\|_\infty\max_{[Re^{-\omega\bar a},\,R]}f<R.
\end{equation*}
\end{example}
\section*{Acknowledgments}
The author  thanks prof. Radu Precup for valuable discussions on the subject.

\end{document}